\documentclass[11pt]{article}
\usepackage[margin=2.5cm]{geometry}
\usepackage[utf8]{inputenc}
\usepackage[OT2,T1]{fontenc}
\usepackage{amsmath,amssymb,amsthm,amsxtra,bbm,cancel,xcolor,fancybox,graphicx,mathtools,multirow,titling,url,wasysym,mathcomp,tcolorbox,mathrsfs,tikz,stmaryrd,amssymb,titlesec,mathdots}
\usepackage[all,cmtip]{xy}
\usepackage{mathtools}
\usepackage{tikz-cd}
\usepackage{scalerel,stackengine}
\usepackage[shortlabels]{enumitem}
\usepackage{dynkin-diagrams}
\usepackage{pythonhighlight}
\usepackage{hyperref}
\usepackage{cleveref}
\usepackage[
	backend=biber, 
	bibencoding=utf8, 
	style=alphabetic,
	maxcitenames=99,
	mincitenames=99,
	maxbibnames=99,
	minbibnames=99
]{biblatex}
\pagecolor{white} 

\allowdisplaybreaks 

\usepackage{listings}
\definecolor{codegray}{gray}{0.9}
\definecolor{darkgreen}{RGB}{0,128,0} 
\makeatletter
\newcommand{\vast}{\bBigg@{4}}
\newcommand{\Vast}{\bBigg@{5}}
\makeatother 

\def\and{\text{and}}
\def\arb{\text{arb}}

\def\Cay{\text{Cay}}

\def\im{\text{im}}

\def\maxarb{\text{maxarb}}

\def\minarb{\text{minarb}}

\def\tr{\mathrm{tr}}

\def\cc{\mathbb{C}}

\def\ee{\mathbb{E}}

\def\pp{\mathbb{P}}

\def\rr{\mathbb{R}}

\def\rrn{{\rr^n}}

\def\zz{\mathbb{Z}}

\def\mc#1{\mathcal{#1}}

\def\mcA{\mc{A}}

\def\mcB{\mc{B}}

\def\mcF{\mc{F}}

\def\mcK{\mc K}

\def\mcN{\mathcal{N}}

\def\mcP{{\mc P}}

\def\mcR{\mathcal{R}}

\def\mcS{\mc S}

\def\mcX{\mathcal{X}}

\def\infinity{\infty}

\def\qaq{\quad \and\quad}

\DeclareSymbolFont{cyrletters}{OT2}{wncyr}{m}{n}
\DeclareMathSymbol{\Sha}{\mathalpha}{cyrletters}{"58}

\stackMath
\newcommand\reallywidehat[1]{%
\savestack{\tmpbox}{\stretchto{%
  \scaleto{%
    \scalerel*[\widthof{\ensuremath{#1}}]{\kern-.6pt\bigwedge\kern-.6pt}%
    {\rule[-\textheight/2]{1ex}{\textheight}}
  }{\textheight}%
}{0.5ex}}%
\stackon[1pt]{#1}{\tmpbox}%
}
\theoremstyle{definition}\newtheorem{thm}			{Theorem}
\theoremstyle{definition}\newtheorem*{thm*}			{Theorem}
\theoremstyle{definition}
\theoremstyle{definition}
\theoremstyle{definition}
\theoremstyle{definition}
\theoremstyle{definition}
\theoremstyle{definition}
\theoremstyle{definition}
\theoremstyle{definition}
\theoremstyle{definition}
\theoremstyle{definition}
\theoremstyle{definition}
\theoremstyle{definition}\newtheorem{conjecture}[thm]	{Conjecture}
\theoremstyle{definition}\newtheorem{cor}[thm]			{Corollary}
\theoremstyle{definition}
\theoremstyle{definition}
\theoremstyle{definition}\newtheorem*{claim*}			{Claim}
\theoremstyle{definition}
\theoremstyle{definition}\newtheorem*{defn*}			{Definition}
\theoremstyle{definition}
\theoremstyle{definition}
\theoremstyle{definition}
\theoremstyle{definition}
\theoremstyle{definition}\newtheorem*{example*}		{Example}
\theoremstyle{definition}
\theoremstyle{definition}
\theoremstyle{definition}\newtheorem*{exer*}			{Exercise}
\theoremstyle{definition}
\theoremstyle{definition}
\theoremstyle{definition}
\theoremstyle{definition}
\theoremstyle{definition}
\theoremstyle{definition}\newtheorem*{goal*}			{Goal}
\theoremstyle{definition}
\theoremstyle{definition}
\theoremstyle{definition}
\theoremstyle{definition}\newtheorem*{keyword*}		{Keyword}
\theoremstyle{definition}\newtheorem{lemma}[thm]		{Lemma}
\theoremstyle{definition}\newtheorem{lem}[thm]			{Lemma}
\theoremstyle{definition}\newtheorem*{lem*}			{Lemma}
\theoremstyle{definition}
\theoremstyle{definition}\newtheorem*{notation*}		{Notation}
\theoremstyle{definition}
\theoremstyle{definition}\newtheorem*{note*}			{Note}
\theoremstyle{definition}
\theoremstyle{definition}
\theoremstyle{definition}\newtheorem*{problem*}		{Problem}
\theoremstyle{definition}\newtheorem*{p*}				{Problem}
\theoremstyle{definition}
\theoremstyle{definition}
\theoremstyle{definition}\newtheorem{prop}[thm]		{Proposition}
\theoremstyle{definition}
\theoremstyle{definition}\newtheorem{question}[thm]		{Question}
\theoremstyle{definition}\newtheorem*{question*}		{Question}
\theoremstyle{definition}
\theoremstyle{definition}
\theoremstyle{definition}\newtheorem*{recall*}			{Recall}
\theoremstyle{definition}\newtheorem{remark}[thm]		{Remark}
\theoremstyle{definition}\newtheorem*{remark*}			{Remark}
\theoremstyle{definition}

\usepackage{booktabs}
\usepackage{tabularx}
\usepackage{array}
\usepackage{tablefootnote}
\usepackage{xltabular}
\usepackage{float}
\usetikzlibrary{arrows.meta}

\hypersetup{
    colorlinks=true,
    linkcolor=blue,
    filecolor=magenta,      
    citecolor=darkgreen,
    urlcolor=cyan,
    pdftitle={Ratios of Bounds on Arborescences},
    pdfpagemode=FullScreen,
} 
\date{November 2026}
\author{Pico Gilman}
\title{Ratios of Bounds on Arborescences}
\numberwithin{thm}{section}

\begin{document}
\maketitle

\begin{abstract}
An arborescence rooted at $v_0$ is a subgraph $T$ of a directed graph $G$ such that $T$ is a spanning tree of $G$ and every edge of $T$ is directed toward $v_0$. Given an Eulerian undirected graph $H$, we wish to bound the number of arborescences that Eulerian orientations of $H$ can have, and determine whether these bounds are tight.

Specifically, for $H = K_{n,m}$, we prove an upper bound and show that upon picking a uniformly random Eulerian orientation this bound is achieved, up to a $1+o(1)$ factor, with high probability. We also prove upper and lower bounds and control the expected number of arborescences for $H=K_n \,\square\, K_m$.

Finally, we use Fourier analysis to compute the number of arborescences for Eulerian orientations of Cayley graphs on finite cyclic groups, constructing a family that has an exponential (in the number of vertices) ratio between the maximal and minimal number of arborescences of Eulerian orientations.
\end{abstract}

\section{Introduction}

\subsection{Background and Main Question}
Let $G=(V,E)$ be a directed graph and let $v_0\in V$ be some vertex. 
An \emph{arborescence rooted at $v_0$} is a subgraph $T$ of $G$ such that $T$ is a spanning tree and every edge of $T$ is directed toward $v_0$. Formally, an arborescence is a subgraph $T$ of $G$ such that every vertex $v\neq v_0$ has out-degree one in $T$, $v_0$ has out-degree zero in $T$, and each vertex of $G$ has a unique directed path to $v_0$ using edges of $T$. We write $\arb_{v_0}(G)$ for the number of arborescences of $G$ rooted at $v_0$.

We wish to study the following question.
\begin{question}\label{main question}
Fix some undirected graph $H$. What are the minimum and maximum numbers of arborescences rooted at some $v_0$ over all Eulerian orientations $G$ of $H$? Write $\minarb_{v_0}(H)$ and $\maxarb_{v_0}(H)$ respectively for these quantities. What can one say about the ratio $\frac{\maxarb_{v_0}(H)}{\minarb_{v_0}(H)}$?
\end{question}

One may think the answer to the previous question is highly dependent on $v_0$; however, the following theorem 
implies $\arb_{u}(G) = \arb_v(G)$ for all $u,v \in V$ when $G$ is Eulerian.\footnote{Recall that an undirected graph $H$ is \emph{Eulerian} if it contains an Eulerian tour---a cycle that uses each edge exactly once---or equivalently when $H$ has no isolated vertices (which will be assumed subsequently), $H$ is connected, and every vertex has even degree. For directed graphs $G$, being Eulerian is instead equivalent to the in-degree equals the out-degree at every vertex and $G$ is strongly connected (i.e., there is a directed path from any vertex to any other vertex).}
Consequently, we write $\arb(G)$ for this quantity and omit the $v_0$ from $\minarb(H)$ and $\maxarb(H)$.
This theorem both vastly simplifies the analysis and allows us to obtain significantly tighter bounds. 

\begin{thm}[``BEST'' Theorem \cite{bestthm}]
Let $G=(V,E)$ be a finite Eulerian directed graph with no isolated vertices.
Fix a vertex $v_0\in V$. Then the number of Eulerian tours (with a fixed first edge originating from $v_0$) of $G$ is
\begin{align*}
\arb_{v_0}(G)\prod_{v\in V}(d(v)-1)!,
\end{align*}
where $d(v)$ is the in-degree at $v$. 
\end{thm}
Finally, an \emph{orientation} $G$ of $H = (V,E')$ is a directed graph obtained by replacing each edge $\{u,v\}\in E'$ with exactly one of the two directed edges $u\to v$ or $v\to u$.

Computing the number of arborescences provides insight into how orienting a graph affects which spanning trees turn into arborescences and which ones get pruned.  It also has connections to the symmetric edge polytope of a graph, which has many geometric interpretations and connections.  For a broad overview of symmetric edge polytopes and how computing the number of arborescences of a graph aids in understanding them, see \cite{dali2022many}. Related results and ideas about symmetric edge polytopes are discussed, for example, in \cite{higashitani2019arithmetic, chen2023facets, kalman2023hstar}. 

\subsection{Prior work}
In \cite{bandekar2024extremalnumberarborescences}, the authors study Question \ref{main question} for $H = K_n$ (with $n$ odd) and $H = K_{n,m}$ (with $n,m$ both even), computing $\minarb(H)$ exactly for both (their Theorems 1.6 and 1.12) and upper bounding only $\maxarb(K_n)$ (their Theorem 1.11). In addition, 
they prove their bound on $\maxarb(K_n)$ is tight if and only if there is a skew Hadamard matrix of size $n+1$. 
They also study the case where $H$ is a multigraph which has an even number of edges between any pair of vertices. They find the unique (up to isomorphism) Eulerian orientation that achieves $\minarb(H)$. 

This suggests that the minimization problem is often more tractable, while determining the maximum can be substantially more difficult. 
We therefore attempt to find bounds for $\minarb(H)$ and $\maxarb(H)$ that are asymptotically sharp up to a multiplicative $1+o(1)$ factor. 

The main tool used by \cite{bandekar2024extremalnumberarborescences} to compute $\arb(G)$ is the Matrix--Tree Theorem, which converts the combinatorial statement to a linear-algebraic one. Recall that the \emph{Laplacian} of a directed graph $G$ is a square matrix $L(G) = (a_{ij})_{ij}$ of size $|V|$ where $a_{ii}$ is the out-degree of the $i$th vertex and for $i\neq j$, $-a_{ij}$ is the number of directed edges from the $i$th vertex to the $j$th vertex.  For an undirected graph $H$, it is defined analogously with $a_{ii}$ as the degree of the $i$th vertex and for $i\neq j$, $-a_{ij}$ is the number of edges between the $i$th and $j$th vertices.

\begin{thm}[Kirchhoff's Matrix--Tree Theorem]\label{matrix tree}
Let $G = (V,E)$ be a directed graph 
and let $L$ be its Laplacian. 
For each $v_0\in V$, let $L^{(v_0)}$ denote the matrix obtained from $L$ by deleting the row and the column corresponding to $v_0$. Then $\arb_{v_0}(G)=\det L^{(v_0)}.$
\end{thm}

In other words, the number of arborescences of $G$ rooted at $v_0$ is the principal cofactor of the Laplacian corresponding to $v_0$. When $G$ is Eulerian, $L$ will always have $0$ as an eigenvalue, and this theorem implies that $\arb(G)$ is the product of the remaining $|V|-1$ eigenvalues divided by $|V|$. 

\subsection{Results}

For graphs $H$ and $H'$, define $H\,\square\, H'$ to be the Cartesian product. Specifically, it is the graph with vertex set $V(H) \times V(H')$ where $(u,v)$ and $(u',v')$ are adjacent if $u=u'$ and $v$ and $v'$ are adjacent in $H'$ or if $v=v'$ and $u$ and $u'$ are adjacent in $H$. 
We generalize their results on $H=K_n$ that are discussed above to $H = K_n \,\square\, K_m$. For brevity, put $A_{n,m} = n^{n-2}m^{m-2}(n+m)^{(n-1)(m-1)} 2^{1-nm}$.

\begin{thm}\label{thm: bounds on knboxkm}
Fix $m\geq 1$ and let $G$ be an Eulerian orientation of $H=K_n\,\square\, K_m$. Then as $n \to \infty$ where $n+m$ is even,
\begin{align*}
(\cosh(1) + o(1))^m \ \leq \  \frac{\arb(G)}{A_{n,m}} \ \leq \  (\sqrt{e}+o(1))^m\left(1 + \frac1m\right)^{\lfloor \frac{m-1}2\rfloor}\ \leq \  (e^{m/2 + (m-1)/2m})(1+o(1)),
\end{align*}
where $\cosh(1) = \frac{e+e^{-1}}{2} \approx 1.54308$. 
\end{thm}

\noindent
Next, we control the number of arborescences of a uniformly randomly chosen Eulerian orientation. 

\begin{thm}\label{prop: random knboxkm}
Fix $m$. Let $G$ be a uniformly random Eulerian orientation of $H=K_n\,\square\, K_m$. Then with high probability as $n\to \infty$ where $n+m$ is even,
\begin{align}
\arb(G) \ = \  e^{m/2}A_{n,m} (1 + o(1)) . \nonumber
\end{align}
\end{thm}

In \cite{bandekar2024extremalnumberarborescences}, the authors compute $\minarb(H)$ for $H=K_{n,m}$. The next two theorems prove $\maxarb(H) < \tfrac e2\minarb(H)$, and show that no $c<\tfrac e2$ suffices (for all $n,m$) by controlling the number of arborescences of a uniformly randomly chosen Eulerian orientation.

\begin{thm}\label{prop:upper bound bipartite}
Let $G$ be an Eulerian orientation of $H=K_{n,m}$. Then
\begin{align*}
\arb(G) \ \leq \  \frac e2 \left(\frac m2\right)^{n-1}\left(\frac n2\right)^{m-1}.
\end{align*}
\end{thm} 

\begin{thm}\label{prop: random bipartite}
Let $G$ be a uniformly randomly chosen Eulerian orientation of $H=K_{n,m}$. Then, with high probability,
\begin{align*}
\arb(G) \ = \  \left(\frac e2 - o(1)\right) \left(\frac m2\right)^{n-1}\left(\frac n2\right)^{m-1}
\end{align*}
as $n,m\to \infty$.
\end{thm}

Finally, we study a new class of graphs, given by $H = \Cay(\zz/N\zz, S)$ for $S = \{\pm1,\ldots,\pm k\}$ to exhibit an exponential (in the number of vertices) ratio between the maximum and minimum number of arborescences. 

\begin{thm}\label{prop: exponential gap}
Let $\mu \approx 2.32471$ be the unique real root of $z^3-3z^2+2z-1 = 0$ and $N \geq 7$. The Eulerian graph $H = \Cay(\zz/N\zz, \{\pm 1,\pm 2,\pm3\})$ satisfies as $N\to \infty$,
\begin{align}
\minarb(H) \ \leq \ \frac{N}{7} \mu^N(1+o(1))\quad \qaq\quad \maxarb(H) \ \geq \ \frac16 3^N (1+o(1)), \nonumber
\end{align}
and therefore
\begin{align*}
\frac{\maxarb(H)}{\minarb(H)} \ \geq \  \frac{7}{6N}\left(\frac3\mu\right)^N(1+o(1)).
\end{align*}
\end{thm}

\textbf{Organization of the paper.} 
In \S2, we prove the above results concerning $H = K_n\,\square\, K_m$ (Theorems \ref{thm: bounds on knboxkm} and \ref{prop: random knboxkm}). In \S3, we prove the above results concerning $H=K_{n,m}$ (Theorems \ref{prop:upper bound bipartite} and \ref{prop: random bipartite}) and classify some orientations that achieve $\maxarb(H)$. Finally, in \S4, we prove the above result concerning $H = \Cay(\zz/N\zz, S)$ (Theorem \ref{prop: exponential gap}).

\textbf{Notation.} In each section, $H$ will denote a graph coming from a family parameterized by at least one variable and $G$ will denote an orientation of $H$.  
We use standard asymptotic notation; when writing little $o$ or big $O$, we take all the variables to infinity (at any relative rate). The phrase ``with high probability'' means the probability goes to $1$ as the variables go to infinity. We write $[n]$ for $\{1,2,\ldots,n\}$. All graphs $G$ and $H$ considered are simple and Eulerian.

We use various matrix norms throughout, and we use the following notation for each norm: $\|A\|$ for operator norm, $\|A\|_F$ for Frobenius norm (i.e., the $\ell^2$ norm of the list of matrix entries), and $\|A\|_1$ for the trace norm. When taking the norm of a vector, we mean the standard $\ell^2$ norm.

\section{Bounds for $K_n\,\square\, K_m$}

In this section, we discuss Eulerian orientations $G$ of $H = K_n \,\square\, K_m$. We will think of $m$ as a fixed constant, though the same proofs hold when $m$ grows slowly with $n$. 

In \cite{bandekar2024extremalnumberarborescences}, the authors prove that for complete graphs $H=K_n$, the upper and lower bounds on arborescences differ by a factor limiting to $C_0 = \frac{\sqrt e}{\cosh(1)} \approx 1.06846$ as $n\to \infty$. This corresponds to $m=1$.

We will prove that the upper and lower bounds for $\arb(G)$ differ by $C_0^me^{(m-1)/2m}$ as $n\to \infty.$ Note that for each choice of $m$, we only take this limit over $n$ for which $n + m$ is even so that $H$ is Eulerian. 

\begin{lem}\label{spanning tree of product}
The number of spanning trees of $H$ is $n^{n-2}m^{m-2}(n+m)^{(n-1)(m-1)}$.
\end{lem}
\begin{proof}
The spectrum of $L(G \,\square\, G')$ is the multiset of $\mu_i + \mu'_j$ for $\mu_1,\ldots,\mu_{|V(G)|}$, the eigenvalues of $L(G)$, and $\mu'_1,\ldots,\mu'_{|V(G')|}$, the eigenvalues of $L(G').$ Applying \cite[Lemma 13.2.4]{godsil2001algebraic} (the undirected version of the Matrix Tree Theorem) now gives the result as the spectrum of $L(K_n)$ is $0,n,n,\ldots,n$, with $n$ repeated $n-1$ times.
\end{proof}

This motivates the use of $A_{n,m} = n^{n-2}m^{m-2}(n+m)^{(n-1)(m-1)} 2^{1-nm}$ in Theorem \ref{thm: bounds on knboxkm} as this is a reasonable initial estimate on the expected number of arborescences of a given Eulerian orientation.

\begin{proof}[Proof of Theorem \ref{thm: bounds on knboxkm}.]
In this proof, all big $O$s and little $o$s are as $n\to\infty$ and may depend on $m$.
Fix some Eulerian orientation $G$ of $H = K_n\,\square\, K_m$ and let $M$ be the skew-adjacency matrix of $G$ (i.e., the matrix $M = \{m_{ij}\}_{ij}$ where $m_{ij}$ is the number of directed edges from vertex $i$ to vertex $j$ minus the number of directed edges from vertex $j$ to vertex $i$). 
Vertices of $G$ (and $H$) will be denoted by $(a,i)$ where $a \in [m]$ and $i \in [n]$.

Observe that the all-ones vector $\mathbf 1 = (1,1,\ldots,1)^{\mathsf T}$ is an eigenvector of both $M$ and $L(H)$ with eigenvalue $0$. On the subspace $\mathbf 1^\perp$, $L(H)$ is positive definite, and thus $L(H)^t$ is well-defined for any $t\in \rr$. 
Put $B = L(H)^{-1/2}ML(H)^{-1/2}$. Then
by Theorem \ref{matrix tree} and Lemma \ref{spanning tree of product}, we have 
\begin{align*}
\frac{\arb(G)}{A_{n,m}} \ = \ \frac{\det_{\mathbf 1^\perp}\left(\frac{L(H)-M}{2}\right)}{nmA_{n,m}} \ = \ \frac{\det_{\mathbf 1^\perp}(L(H)-M)}{\det_{\mathbf 1^\perp}L(H)} \ =  \ \det_{\mathbf 1^\perp}(I-B), 
\end{align*}
where $\det_{\mathbf 1^\perp}$ denotes the determinant of $I-B$ on the invariant subspace $\mathbf 1^\perp.$ 
We will bound the right hand side, and accordingly restrict to $\mathbf 1^\perp$ for the remainder of the proof. 

Let $J_n$ denote the all-ones matrix, let $p=\frac1n J_n$ be the orthogonal projection (in $\rrn$) onto the constant vectors, and put $q=I_n-p,$ so $q$ projects onto the orthogonal complement.
Consider projections $P=I_m\otimes p$ and $Q=I_m\otimes q$ of $\rr^{nm}$. 
Decompose $B$ with respect to the decomposition $\mathbf 1^\perp = (\im(P) \cap \mathbf 1^\perp) \oplus \im(Q)$ as 
\begin{align}
B \ = \ \begin{bmatrix} X & Y \\ -Y^{\mathsf T} & Z \end{bmatrix}. \label{defining X}
\end{align}
Observe that $X$ (and $Z$) are skew-symmetric, and thus $\det(I-X) \geq 1.$
The proof now follows immediately from the following three lemmas. Their proofs will use the notation of this proof. 
\end{proof}

\begin{lem}\label{knboxkm: Y is negl}
We have 
\begin{align}
\det(I-B) \ = \ \left(1 + o(1)\right)\det(I-X)\det(I-Z).
\end{align}
\end{lem}

\begin{lem}\label{prop:control det i-z}
We have 
\begin{align}
(\cosh(1)+o(1))^m \ \leq \ \det(I-Z) \ \leq \ (\sqrt e+o(1))^m.
\end{align}
\end{lem}

\begin{lem}\label{prop: control det i-x}
We have $\det(I-X) \leq (1+\frac1m)^{r}$ for $r = \lfloor \frac{m-1}{2}\rfloor$.
\end{lem}

By carefully keeping track of bounds, the previous lemmas hold when $m = o(n^{1/4})$ with resulting error terms of the form $O(m/n^{1/4})$. The natural question then arises: what happens for $m$ and $n$ varying without restriction? 

Note that we will use the standard bounds 
\begin{align}
\|AB\|_F \ \leq \  \|A\|_F\|B\| \qaq \|AB\|_1 \ \leq \  \|A\|_1\|B\| \label{op bounds}
\end{align} 
throughout the following proofs.

\begin{proof}[Proof of Lemma \ref{knboxkm: Y is negl}.]
Put 
$E=Y^{\mathsf T}(I-X)^{-1}Y$ so that 
\begin{align}
\det(I-B) \ = \  \det(I-X) \det\left(I-Z+Y^{\mathsf T}(I-X)^{-1}Y\right) \ = \ \det(I-X) \det(I-Z+E). \nonumber
\end{align}
Recall that $I-Z$ is invertible, so $\det(I-Z+E) = \det(I-Z) \det\left(I+(I-Z)^{-1}E\right)$. It thus suffices to show $\det\left(I+(I-Z)^{-1}E\right) = 1+o(1).$
By \cite[(3.5)]{Simon2005TraceIdeals}, any matrix $A$ satisfies $|\det(I+A)-1|\leq e^{\|A\|_1}-1$. Additionally, recall that $Z$ is skew-symmetric so $\|(I-Z)^{-1}\| \leq 1$. Then applying \eqref{op bounds}, gives the bounds
\begin{align*}
\|(I-Z)^{-1}E\|_1 \ \leq \  \|E\|_1 \ = \ \|YY^{\mathsf T} (I-X)^{-1}\|_1 \ \leq \ \|Y^{\mathsf T}\|_F  \|(I-X)^{-1}Y\|_F \ \leq \  \|Y\|_F^2, 
\end{align*}
so it suffices to show $\|Y\|^2_F = o(1)$. 

We will first bound $\|PMQ\|_F^2.$
Decompose $M = M_{\mathrm{hor}}+M_{\mathrm{ver}},$ where $M_{\mathrm{hor}}$ is the contribution from edges inside the $K_n$-fibers and $M_{\mathrm{ver}}$ is the contribution from the $K_m$-direction.

For each $a \in [m]$, let $M_a$ be the skew-adjacency matrix of the orientation induced on the $a$-th $K_n$-fiber. Then
$M_{\mathrm{hor}} = \operatorname{diag}(M_1,\ldots,M_m).$ For each $a$, observe that $\mathbf{1}_n^{\mathsf T}M_a\mathbf{1}_n = 0$ by skew-symmetry, so
\begin{align*}
pM_aq \ = \  -\frac1n\mathbf 1_n (M_a\mathbf 1_n)^{\mathsf T} \quad \text{ and therefore } \quad  \|pM_aq\|_F^2 \ = \  \frac1n\|M_a\mathbf 1_n\|^2,
\end{align*}
by $\|uv^{\mathsf T}\|_F^2 = \|u\|^2\|v\|^2$.

At each vertex, looking only at its own $K_n$ component, the in- and out-degrees differ by at most $m-1$, so for each $i$, $|(M_a\mathbf 1_n)_i|\leq m-1,$ and summing yields $\|M_a\mathbf 1_n\|^2\le n(m-1)^2.$ Thus $\|pM_aq\|_F^2\le (m-1)^2,$ and summing over the $m$ fibers gives $\|PM_{\mathrm{hor}}Q\|_F^2 \leq m(m-1)^2.$

We next consider the vertical part. For distinct $a,b \in [m]$, the block between the $a$-th and $b$-th fibers is diagonal with $\pm1$ entries. Put $D_{ab}=\operatorname{diag}(\varepsilon_{ab}(1),\ldots,\varepsilon_{ab}(n)),$ where each $\varepsilon_{ab}(i)\in\{\pm1\}$ records the orientation of the edge between $(a,i)$ and $(b,i)$ (specifically, it is $+1$ when the edge points from $(a,i)$ to $(b,i)$) and put $\varepsilon_{aa}(i) =0$ for all $a,i$. Recalling the definition of $p$,  
we have
\begin{align*}
pDq \ = \  \frac1n\mathbf 1_n(qD\mathbf 1_n)^T, \qaq  \|pDq\|_F^2 \ = \  \frac1n\|qD\mathbf 1_n\|^2 \ \leq \  \frac1n\|D\mathbf 1_n\|^2 \ = \  1.
\end{align*}
There are $m(m-1)$ choices of $(a,b)$ and thus $\|PM_{\mathrm{ver}}Q\|_F^2\leq  m(m-1).$
Thus, $\|PMQ\|_F^2 \leq m(m-1)^2+m(m-1) =  m^2(m-1)$ since the blocks are disjoint.
Recall that $Y=PBQ=P L(H)^{-1/2}ML(H)^{-1/2}Q$, so therefore
\begin{align*}
\|Y\|_F^2 \ \leq \  \frac1{mn}\|PMQ\|_F^2 \ \leq \  \frac{m^2(m-1)}{mn} \ = \  \frac{m(m-1)}n \ = \ o(1),  
\end{align*}
where the first inequality holds because on the image of $P$ the eigenvalues of $L(H)$ are $m$, and on the image of $Q$ the eigenvalues of $L(H)$ are either $n$ or $n+m \geq n$. 
\end{proof}

\begin{proof}[Proof of Lemma \ref{prop:control det i-z}.]
We will first prove that, up to a $(1+o(1))$ factor, $\det(I-Z)$ can be computed as if the fibers do not interact. 
That is, we aim to show
\begin{align}
\det(I-Z) \ = \  \left(1+O\left(n^{-1/2}\right)\right)\prod_{a=1}^m \det_{\mathbf 1_n^\perp}\left(I-\frac1n qM_aq\right),
\label{use me}
\end{align}
where, as before, we are taking the determinant on the subspace $\mathbf 1_n^\perp$.
On 
the image of $Q$, write 
\begin{align*}
H_Q \ = \ QM_{\mathrm{hor}}Q \ = \ \bigoplus_{a=1}^m qM_aq
\quad \qaq \quad
V_Q \ = \ QM_{\mathrm{ver}}Q.
\end{align*}
Thus, $QMQ=H_Q+V_Q.$
Let $K=L(K_m)\otimes I_{\mathbf 1_n^\perp}$, write $S = \left(I+\tfrac Kn\right)^{-1/2},$ and put $\Delta = S-I$, so
\begin{align*}
L(H)^{-1/2}\big|_{\operatorname{im}(Q)} \ = \ n^{-1/2}\left(I+\frac Kn\right)^{-1/2} \ = \ n^{-1/2} S.
\end{align*}
Since $\|K\| = O(1)$, we have $\|\Delta\| = O(n^{-1})$. We have $Z=\frac1n(I+\Delta)(H_Q+V_Q)(I+\Delta) = \frac1n (I+\Delta)QMQ(I+\Delta)$, so $ Z=(QMQ)/n+R,$
where
\begin{align*}
R \ = \ \frac1n\Bigg(\Delta(QMQ)+(QMQ)\Delta+\Delta(QMQ)\Delta\Bigg)
\end{align*}
is the error term, which we will bound term-wise.

Since $\|M\|_F^2=2|E(K_n\,\square\, K_m)|=mn(n+m-2)=O(n^2),$ it follows from repeated application of \eqref{op bounds} (and using that $Q$ is a projection and $\|\Delta\| = O(n^{-1})$) that $\|R\|_F=O\left(\frac1n\right).$
Since $R$ acts on a space of dimension $m(n-1)$, its trace norm satisfies
\begin{align*}
\|R\|_1 \ \leq \  \sqrt{m(n-1)}\|R\|_F \ = \ O(n^{-1/2}).
\end{align*}

Consequently, by the same argument as the previous lemma, we have $\det(I-Z) = (1+O(n^{-1/2})) \det(I -\frac1n (H_Q+V_Q)).$
We next show that the contribution from $V_Q$ is asymptotically negligible. Put $A=\frac{1}{n}\left(I-\frac{H_Q}{n}\right)^{-1}V_Q$ so that we have
\begin{align}
\det\left(I-\frac{H_Q+V_Q}{n}\right) \ = \ \det\left(I-\frac{H_Q}{n}\right) \det(I-A).
\end{align}
We wish to show $\det(I-A) = 1+o(1)$. Since $H_Q$ is block diagonal with respect to the decomposition into the $m$ fibers, the matrix $\left(I-H_Q/n\right)^{-1}$ is also block diagonal. On the other hand, $V_Q$ has zero diagonal fiber blocks. Thus $A$ has zero diagonal fiber blocks, so $\tr(A) = 0$.
Recalling that $V_Q$ satisfies $\|V_Q\| \leq \|M_{\mathrm{ver}}\| \leq m-1$ and $\|V_Q\|_F^2 \leq nm(m-1)$, we conclude
\begin{align*}
\|A\| \ \leq \  \frac{1}{n}\left\|\left(I-\frac{H_Q}{n}\right)^{-1}\right\|\|V_Q\| \ = \ O(n^{-1}), \
\|A\|_F \ \leq \  \frac{1}{n}\left\|\left(I-\frac{H_Q}{n}\right)^{-1}\right\|\|V_Q\|_F \ = \ O(n^{-1/2})
\end{align*}
which together imply 
\begin{align*}
\left|\log\det(I-A)\right| \ = \ \left|\sum_{k=1}^{\infty}\frac{\operatorname{tr}(A^k)}{k}\right| \ = \ \left|\sum_{k=2}^{\infty}\frac{\operatorname{tr}(A^k)}{k}\right| \ \leq \ \|A\|_F^2\sum_{k=2}^{\infty}\frac{\|A\|^{k-2}}{k} \ = \ O(n^{-1})
\end{align*}
by the Schatten norm inequality $\left|\operatorname{tr}(A^k)\right| \leq \|A^2\|_1\|A\|^{k-2} \leq \|A\|_F^2\|A\|^{k-2}.$ Then, exponentiating both sides gives $\det(I-A)=1+O(n^{-1}).$
Expanding the determinant block-by-block implies \eqref{use me}. It therefore suffices to bound each term in the product between $\cosh(1) + o(1)$ and $\sqrt{e}+o(1)$. 

Fix some fiber $a$. 
Recall $\|M_a\mathbf 1_n\|^2\leq n(m-1)^2.$ Put $e_0=\frac1{\sqrt n}\mathbf 1_n$ and choose an orthonormal basis of $\rrn$ whose first vector is $e_0$. In this basis, $M_a$ has the block form
\begin{align*}
M_a \ = \ \begin{pmatrix} 0 & -u_a^{\mathsf T} \\ u_a & C_a \end{pmatrix},
\end{align*}
where $C_a=qM_aq\big|_{\mathbf 1_n^\perp}.$ Moreover,  $\|u_a\| = \|qM_ae_0\| \leq n^{-1/2} \|M_a\mathbf 1_n\| \leq m-1.$

Taking the Schur complement gives
\begin{align*}
\det(nI-M_a) \ = \ n\det\left(nI-C_a+\frac1n u_au_a^{\mathsf T}\right) \ = \ n\det(nI-C_a)\left(1+\frac1n u_a^{\mathsf T}(nI-C_a)^{-1}u_a\right).
\end{align*}
Since $C_a$ is skew-symmetric, 
$\|(nI-C_a)^{-1}\|\leq n^{-1}$ and so the second term is bounded by $m^2n^{-2}.$
Therefore we obtain
\begin{align*}
\det_{\mathbf 1_n^\perp}\left(I-\frac1n qM_aq\right) \ = \ (1+O(n^{-2}))\frac{\det(nI-M_a)}{n^n},
\end{align*}
which is lower bounded by $\frac{e+e^{-1}}{2} + o(1) = \cosh(1) + o(1)$ by the proof of  
\cite[Theorem 1.4]{bandekar2024extremalnumberarborescences} (since each Pfaffian is an odd integer) and upper bounded by $\sqrt{e}+o(1)$ by the proof of \cite[Theorem 1.11]{bandekar2024extremalnumberarborescences} since $m$ is constant. 
\end{proof}

\begin{proof}[Proof of Lemma \ref{prop: control det i-x}.]
When $r = 0$, corresponding to $m\in \{1,2\}$, this lemma is immediate.
Recall $r = \lfloor \frac{m-1}{2}\rfloor$.
Define
\begin{align*}
\alpha_{ab} \ = \ \frac1n\sum_{i=1}^n\varepsilon_{ab}(i)
\end{align*}
and let $C = (\alpha_{ab})_{a,b=1}^m$ so that $C$ is real and skew-symmetric.

Let $\mcP = \im(P)\cap \mathbf 1^{\perp}$. 
The horizontal part of $M$ makes no contribution to $PMP$, since $pM_ap  = 0$ for each $a$. Moreover, the $(a,b)$ block of $PM_{\mathrm{ver}}P$ satisfies $pD_{ab}p = \alpha_{ab}p$.
Consequently, under the above identification,
$PMP\big|_{\mcP} = C\big|_{\mathbf 1_m^\perp}.$

The Eulerian condition on each fiber implies $C\mathbf 1_m = 0$. Thus, $C$ is well-defined on $\mathbf 1_m^\perp$ and satisfies $X = \frac1mC\big|_{\mathbf 1_m^\perp}$ since $X$ is the $(\im P\cap \mathbf 1^\perp)$ component of $B$.
Fix $a$ and consider the $m-1$ numbers $\alpha_{ab}$ with $b\neq a$. They belong to $[-1,1]$ and have sum zero. Since $x^2\leq |x|$ for $|x|\leq1$, we have
\begin{align*}
\sum_{b\neq a}\alpha_{ab}^2 \ \leq \ \sum_{b\neq a}|\alpha_{ab}| \ \leq \ 2r,
\end{align*}
because the sum of the positive terms is bounded by $r$ (and the sum of all $\alpha_{ab}$ is $0$). Summing over the $m$ rows gives $\|C\|_F^2 \leq 2mr$ since the positive and negative sums have equal absolute value and it is impossible to simultaneously have more than $r$ entires that are negative terms and more than $r$ entries that are positive terms. 

On $\mcP$, let $\{\pm i\lambda_1,\ldots,\pm i\lambda_r\}$ be the eigenvalues with multiplicity of $X$. Then $2\sum_{j=1}^r\lambda_j^2 = \|X\|_F^2 \ \leq \ \frac{2r}{m},$ and the arithmetic--geometric mean inequality gives
\begin{align*}
\det(I-X) \ = \ \prod_{j=1}^r(1+\lambda_j^2)\ \leq \ \left(1+\frac1r\sum_{j=1}^r\lambda_j^2\right)^r\ \leq \ \left(1+\frac1m\right)^r. \tag*{\qedhere}
\end{align*}
\end{proof}

\begin{remark}
This upper bound is sharp when $m\leq 3,$ and whenever there is a skew-Hadamard matrix of size $m+1$; however, it is never sharp when $m>1$ and $m\equiv 1 \pmod 4$. In addition, there are easy bounds $(1+\frac1m)^{r} \leq e^{(m-1)/2m} \leq \sqrt{e}$. Finally, determining the upper bound of $\det(I-X)$ relates to the problem of finding a $\pm1$-valued matrix that maximizes the determinant.
\end{remark}

We now work towards a proof of Theorem \ref{prop: random knboxkm}. In light of Lemma \ref{knboxkm: Y is negl}, we need to understand $\det(I-X)$ and $\det(I-Z)$ when $X$ and $Z$ come from uniformly random Eulerian orientations of $H$. The following two lemmas together immediately imply Theorem \ref{prop: random knboxkm}.

\begin{lem}\label{randomness of i-x}
If $X$ comes from a uniformly random Eulerian orientation of $H$ then $\det(I-X) = 1+o(1)$ with high probability as $n\to \infinity$.
\end{lem}

\begin{lem}\label{randomness of i-z}
If $Z$ comes from a uniformly random Eulerian orientation of $H$, then $\det(I-Z) = (\sqrt{e}+o(1))^m$ with high probability as $n \to \infty.$
\end{lem}

\begin{proof}[Proof of Lemma \ref{randomness of i-x}.]
Let $\Omega_{\mathrm{ver}}$ be the set of orientations of the vertical edges. 
For a vertical orientation $\omega$, define the vertical excess at $(a,i)$ by
\begin{align*}
t_{a,i}(\omega) \ = \ \sum_{b=1}^m\varepsilon_{ab}(i) \quad \text{ so that } \quad 
\mcF \ = \ \left\{ \omega: \sum_{i=1}^nt_{a,i}(\omega)=0 \text{ for every }a \in [n] \right\}
\end{align*}
is the set of $\omega$ where it is possible to extend $\omega$ to an Eulerian orientation, since the excesses in each horizontal component must sum to zero. Let $\mu_n$ denote the distribution on $\Omega_{\mathrm{ver}}$ of the vertical edges induced by a uniformly random Eulerian orientation and let $\nu_n$ be the uniform distribution on $\Omega_{\mathrm{ver}}$. We introduce $\nu_n$ because controlling $\nu_n(\cdot \mid \mcF)$ suffices and we can move from $\mu_n$ to $\nu_n$ at the cost of a (large) factor that is independent of $n$. 

When a vertical orientation $\omega\in\mcF$ is fixed, the horizontal orientations in the $m$ fibers may be chosen independently. Let $N_n(\delta)$ denote the number of orientations of $K_n$ having excess sequence $\delta$. Then the number of Eulerian orientations of $H = K_n \,\square\, K_m$ extending $\omega$ is 
\begin{align*}
W(\omega) \ = \ \prod_{a=1}^m N_n(-t_{a,1}(\omega),\ldots,-t_{a,n}(\omega)) \ = \ \mcK_n^m \exp\left( -\frac1{2n}\sum_{a=1}^m \sum_{i=1}^nt_{a,i}(\omega)^2+o(1) \right),
\end{align*}
by \cite[Theorem 4.4]{McKayWang1996}, where
\begin{align}
\mcK_n \ = \  n^{1/2} \left(\frac{2^{n+1}}{n\pi}\right)^{(n-1)/2} e^{-1/2} \label{expected number of tourneys}
\end{align}
is a constant independent of $\omega$.
Since $|t_{a,i}(\omega)| \leq m-1,$ there are positive constants $c_m<C_m$ such that for sufficiently large $n$ and every $\omega\in\mcF$, we have $W(\omega)\mcK_n^{-m} \in [c_m, C_m].$

It follows that, for every event $\mcA\subseteq\Omega_{\mathrm{ver}}$,
\begin{align}
\mu_n(\mcA) \ = \ \frac{\sum_{\omega\in\mcA\cap\mcF}W(\omega)} {\sum_{\omega\in\mcF}W(\omega)}\ \leq \  \frac{C_m}{c_m} \frac{|\mcA\cap\mcF|}{|\mcF|} \ = \ \frac{C_m}{c_m}\nu_n(\mcA\mid\mcF).
\label{eq: compare vertical measures}
\end{align}

It remains to obtain concentration under $\nu_n(\cdot\mid\mcF)$. Let $T_i = (t_{1,i},\ldots,t_{m,i}).$ Note that under $\nu_n$, the vectors $T_1,\ldots,T_n$ are independent and identically distributed, have mean zero, and lie in $\mathbf 1_m^\perp$. They therefore can be seen as a random walk, where the return probability has a known form. Specifically, the lattice local central limit theorem \cite[Theorem 2.1.1]{lawler2010random} applied to the random walk with increments $T_i$ on the $(m-1)$-dimensional lattice generated by the $T_i$, gives
\begin{align}
\nu_n(\mcF) \ = \ \pp\left(\sum_{i=1}^nT_i=0\right) \ = \ \Theta_m\left(n^{-(m-1)/2}\right),\label{eq: vertical local clt}
\end{align}
where $n$ is restricted to the parity class for which Eulerian orientations exist (i.e. $n+m$ even).  
For fixed $a\neq b$, under $\nu_n$, the variables $\varepsilon_{ab}(1),\ldots,\varepsilon_{ab}(n)$ are independent uniform signs. Hoeffding's inequality and \eqref{eq: vertical local clt} therefore give
\begin{align*}
\nu_n\left(|\alpha_{ab}|\geq u\mid\mcF\right) \ \leq \  \frac{\nu_n\left(\left|\sum_{i=1}^n\varepsilon_{ab}(i)\right|\geq nu\right)}{\nu_n(\mcF)} \ \leq  \ O\left(n^{(m-1)/2}e^{-nu^2/2}\right)
\end{align*}
for every $u>0$. Taking $u = \sqrt{(m+9)n^{-1}\log n}$, applying a union bound over the $O(m^2)$ many pairs $a\neq b$, and using \eqref{eq: compare vertical measures} gives
\begin{align*}
0 \ \leq \   \log\det(I-X) \ = \  \sum_{j=1}^r\log(1+\lambda_j^2) \ \leq \ \sum_{j=1}^r\lambda_j^2\ = \ \frac12\|X\|_F^2 \ = \ O\left(\frac{\log n}{n}\right)
\end{align*}
with high probability, and exponentiating gives the result.
\end{proof}

\begin{proof}[Proof of Lemma \ref{randomness of i-z}.]
We show the result for $m=1$ 
as \eqref{use me} then implies the result for all $m$.

Let $M$ be the skew-adjacency matrix of $G$ and $\mathbf 1$ denote the (length $n$) all $1$s vector. The Laplacian of $G$ satisfies $L(G)=\frac12(L(K_n)-M)=\frac n2\left(I-\frac1nM\right)$ on $\mathbf 1^\perp$. By Theorem \ref{matrix tree}, it suffices to show 
\begin{align}
\det_{\mathbf 1^\perp} \left(I-\frac1n M \right) = \sqrt{e} + o(1) \label{goal of prop 3.4}
\end{align}
with high probability.

Let the eigenvalues of $M|_{\mathbf 1^\perp}$ be $\pm i\lambda_1,\ldots,\pm i\lambda_r$ for $r=\frac{n-1}{2}$ and put $x_j=\lambda_j^2n^{-2}$. Then,
\begin{align}
\det_{\mathbf 1^\perp}\left(I-\frac1nM\right)\ = \ \prod_{j=1}^r\left(1+x_j\right). \label{det is prod eigenvalues}
\end{align}
When $\|M\|\le C\sqrt{n\log n}$ for some fixed constant $C$, we have $\max_j x_j =o(1).$ 
Using the approximation $\log(1+x)=x+O(x^2)$ and $2\sum_{j=1}^r\lambda_j^2=\|M\|_F^2=n(n-1),$ we conclude
\begin{align*}
\sum_{j=1}^r\log(1+x_j)  \ = \ \sum_{j=1}^r x_j+O\left(\sum_{j=1}^r x_j^2\right) \ = \ \frac{n-1}{2n} + O\left(\left(\max_j x_j\right)\sum_{j=1}^r x_j\right) \ = \  \frac{n-1}{2n} + o(1). 
\end{align*}
Exponentiating both sides and using \eqref{det is prod eigenvalues} implies \eqref{goal of prop 3.4}. It therefore suffices to prove $\|M\| = O(\sqrt{n\log n})$ with high probability.

Let $B$ be the skew-adjacency matrix of a uniformly random (not necessarily Eulerian) orientation of $K_n$. 
Let $\mcR$ be the event that the orientation is Eulerian so $M$ has the same distribution as $B$ conditioned on $\mcR$.

We first prove a tail bound for $\|B\|$. For fixed $u,v\in S^{n-1}$ (the $(n-1)$-dimensional sphere), we have $u^{\mathsf T}Bv=\sum_{i<j}B_{ij}(u_iv_j-u_jv_i).$ The summands are independent, mean-zero, bounded, and satisfy $\sum_{i<j}(u_iv_j-u_jv_i)^2=\|u\|^2\|v\|^2-(u^{\mathsf T}v)^2\le 1.$ Thus, Hoeffding's inequality gives
\begin{align}
\pp(|u^{\mathsf T}Bv|\ge t)\ \leq \  2e^{-t^2/2}. \label{hoeffding}
\end{align}
Let $\mcN$ be a $1/4$-net of $S^{n-1}$ with $|\mcN|\leq (1+\frac{2}{1/4})^n = 9^n$. 
By the net bound for the operator norm (see, for example, \cite[Lemma 4.4.1]{vershynin2018high}), a union bound, and \eqref{hoeffding}, we have
\begin{align*}
\pp(\|B\|\ge s)\ \leq \ \pp\left(\frac{1}{1-2(1/4)}\max_{u,v\in \mcN} |u^{\mathsf T}Bv|  \geq s\right) \ \leq \  2 |\mcN|^2e^{-s^2/8}.
\end{align*}
McKay \cite{mckay1990asymptotic} has an asymptotically tight enumeration of Eulerian orientations (i.e., the constant in \eqref{expected number of tourneys}); however, for our purposes the naive bound $\pp(\mcR)\geq \exp(-C_0n\log n)$ for some absolute constant $C_0>0$ suffices. We can now conclude
\begin{align*}
\pp(\|M\|\ge s)\ = \ \pp(\|B\|\ge s\mid \mcR)\ \leq \ \frac{\pp(\|B\|\ge s)}{\pp(\mcR)} \ \leq \  2\cdot 9^{2n}\exp\left(C_0n\log n-\frac{s^2}{8}\right),
\end{align*}
whereupon taking $s = 4\sqrt{C_0n\log n}$ finishes the proof.
\end{proof}

\section{Bounds for $K_{n,m}$}
In this section, we discuss Eulerian orientations $G$ of $H = K_{n,m}$. Note that $H$ being Eulerian implies $m$ and $n$ are even, which will therefore be assumed throughout this section.
In \cite[Theorem 1.12]{bandekar2024extremalnumberarborescences}, the authors prove that 
\begin{align*}
\arb(G) \ \geq \  \left(\frac m2\right)^{n-1}\left(\frac n2\right)^{m-1}
\end{align*}
with equality obtained, uniquely up to isomorphism, by ``blowing up'' a directed $C_4$ into buckets of size $m/2, n/2, m/2,$ and $n/2$.  

\begin{figure}[H]
\centering
\begin{tikzpicture}[nodes=state]
    \tikzstyle{every node}=[draw,shape=circle,inner sep=0,minimum size=2mm,fill=black]
    \tikzset{edge/.style = {->,> = latex}}
    \node at (0,1) (1) {};
    \node at (0,2) (2) {};
    \node at (0,3) (3) {};
    \node at (4,1) (4) {};
    \node at (4,2) (5) {};
    \node at (4,3) (6) {};
    \node at (1.5,0) (7) {};
    \node at (2.5,0) (8) {};
    \node at (1.5,4) (9) {};
    \node at (2.5,4) (10) {};
    \draw[-{Latex[length=5pt]}] (1) to (9);
    \draw[-{Latex[length=5pt]}] (1) to (10);
    \draw[-{Latex[length=5pt]}] (2) to (9);
    \draw[-{Latex[length=5pt]}] (2) to (10);
    \draw[-{Latex[length=5pt]}] (3) to (9);
    \draw[-{Latex[length=5pt]}] (3) to (10);
    \draw[-{Latex[length=5pt]}] (9) to (4);
    \draw[-{Latex[length=5pt]}] (10) to (4);
    \draw[-{Latex[length=5pt]}] (9) to (5);
    \draw[-{Latex[length=5pt]}] (10) to (5);
    \draw[-{Latex[length=5pt]}] (9) to (6);
    \draw[-{Latex[length=5pt]}] (10) to (6);
    \draw[-{Latex[length=5pt]}] (4) to (7);
    \draw[-{Latex[length=5pt]}] (4) to (8);
    \draw[-{Latex[length=5pt]}] (5) to (7);
    \draw[-{Latex[length=5pt]}] (5) to (8);
    \draw[-{Latex[length=5pt]}] (6) to (7);
    \draw[-{Latex[length=5pt]}] (6) to (8);
    \draw[-{Latex[length=5pt]}] (7) to (1);
    \draw[-{Latex[length=5pt]}] (7) to (2);
    \draw[-{Latex[length=5pt]}] (7) to (3);
    \draw[-{Latex[length=5pt]}] (8) to (1);
    \draw[-{Latex[length=5pt]}] (8) to (2);
    \draw[-{Latex[length=5pt]}] (8) to (3);

    \end{tikzpicture}
    \caption{The minimizing Eulerian orientation of $K_{4,6}$.}
\end{figure}
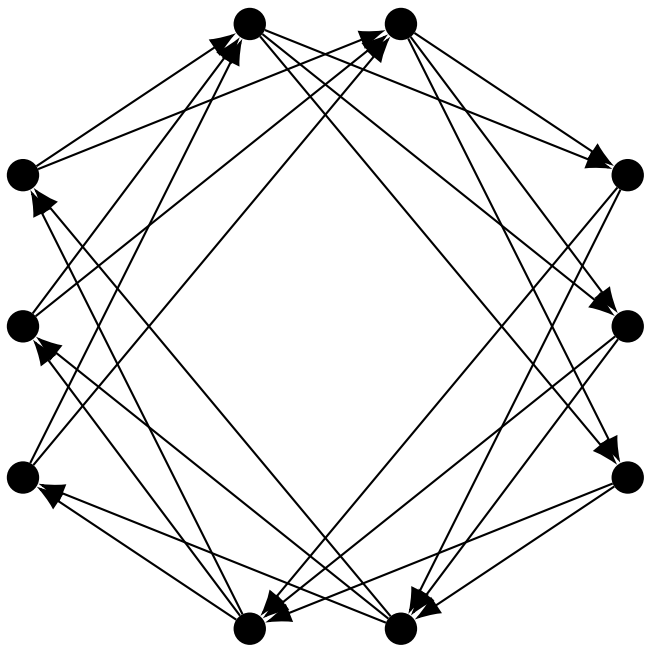

In this section, we prove an upper bound that is a multiplicative factor of $\frac e2$ larger (Theorem \ref{prop:upper bound bipartite}) and show that as $n,m\to \infty$, a uniformly random Eulerian orientation attains this bound asymptotically with high probability (Theorem \ref{prop: random bipartite}). Write $B_{S,T}$ for the submatrix of $B$ with rows $S$ and columns $T$.

We first prove a lemma that bounds terms that appear in the proof of Theorem \ref{prop:upper bound bipartite}.

\begin{lem}\label{lem 31}
Let $B\in\{\pm1\}^{n\times m}$. Then for each $0\le k\le \min\{n,m\}$,
\begin{align*}
\sum_{\substack{S\subseteq[n],\,T\subseteq[m]\\ |S|=|T|=k}} \det(B_{S,T})^2 \ \leq \  \frac{(nm)^k}{k!}.
\end{align*}
\end{lem}
\begin{proof}
Put $A=BB^{\mathsf T}$. By Cauchy-Binet,
\begin{align*}
\sum_{\substack{S\subseteq[n],\,T\subseteq[m]\\ |S|=|T|=k}} \det(B_{S,T})^2 \ = \  \sum_{\substack{S\subseteq[n]\\ |S|=k}} \det(A_{S,S}).
\end{align*}
Let $\lambda_1,\dots,\lambda_n \geq 0$ be the eigenvalues of $A$ which are non-negative since $A$ is positive semidefinite. Diagonalizing $A$ gives
\begin{align*}
\sum_{k=0}^n t^k \sum_{\substack{S\subseteq[n]\\ |S|=k}} \det(A_{S,S}) \ = \  \det(I_n+tA) \ = \  \prod_{i=1}^n(1+t\lambda_i) \ = \ \sum_{k=0}^n t^k e_k(\lambda_1,\dots,\lambda_n),
\end{align*}
where $e_k$ is the $k$th elementary symmetric polynomial:
\begin{align}
e_k(\lambda_1,\dots,\lambda_n) \ = \  \sum_{1\le i_1<\cdots<i_k\le n} \lambda_{i_1}\cdots\lambda_{i_k}. \label{elem sym poly}
\end{align}
By comparing the coefficients of $t^k$, it suffices to bound $e_k(\lambda_1,\ldots,\lambda_n).$
For each set of indices $i_1<\cdots<i_k$, the monomial $\lambda_{i_1}\cdots\lambda_{i_k}$ occurs exactly $k!$ times upon expanding $(\lambda_1+\cdots+\lambda_n)^k$. Since the $\lambda_i$ are all non-negative,
$(\lambda_1+\cdots+\lambda_n)^k \geq  k!e_k(\lambda_1,\dots,\lambda_n)$.
Finally,
\begin{align*}
\lambda_1+\cdots+\lambda_n \ = \ \tr(A) \ = \ \tr(BB^{\mathsf T}) \ = \ \sum_{i=1}^n\sum_{j=1}^m B_{ij}^2  \ = \ nm, 
\end{align*}
because every entry of $B$ is $\pm1$. 
Therefore, we have the following chain of inequalities:
\begin{align*}
\sum_{\substack{S\subseteq[n],\,T\subseteq[m]\\ |S|=|T|=k}} \det(B_{S,T})^2 \ = \ \sum_{\substack{S\subseteq[n]\\ |S|=k}} \det(A_{S,S}) \ = \ e_k(\lambda_1,\dots,\lambda_n) \ \leq \ \frac{(\lambda_1+\cdots+\lambda_n)^k}{k!} \ = \ \frac{(mn)^k}{k!}. \hfill \tag*{\qedhere}
\end{align*}
\end{proof}

\begin{proof}[Proof of Theorem \ref{prop:upper bound bipartite}.]
In the proof of \cite[Theorem 1.12]{bandekar2024extremalnumberarborescences}, it is shown that 
\begin{align}
\arb(G) \ = \ \frac{2}{mn} \sum_{k=0}^{\min(m,n)} \left(\frac m2\right)^{n-k}\left(\frac n2\right)^{m-k}  \sum_{\substack{S\subseteq[n],\,T\subseteq[m]\\ |S|=|T|=k}} \det(B_{S,T})^2, \label{arb g formula bipartite}
\end{align}
where $B$ is a $n\times m$ matrix with entries in $\pm\frac12$ such that each row and column sums to $0$.

To prove the lower bound, the authors compute the $k=0,1$ terms, and observe that all other terms are bounded below by $0$. Lemma \ref{lem 31} shows that the innermost sum is bounded by $(mn/4)^k \frac{1}{k!}$, and thus, 
\begin{align}
\arb(G) \ \leq \ \frac{2}{mn}  \sum_{k=0}^{\min(m,n)}  \left(\frac m2\right)^{n-k}\left(\frac n2\right)^{m-k}\left(\frac m2\right)^{k}\left(\frac n2\right)^{k} \frac{1}{k!} \ \leq \ \frac{2e}{mn} \left(\frac m2\right)^{n}\left(\frac n2\right)^{m}. \tag*{\qedhere}
\end{align}
\end{proof}

Given this upper bound, one may ask if the constant $\frac e2$ can be reduced. The following results show that a smaller constant does not give an upper bound, and show that a random Eulerian orientation will, with high probability, be close to the above bound. 

Let $\mcB_{n,m}$ be the set of all matrices in $\{\pm 1\}^{n\times m}$ having every row and every column sum to $0$. That is,  
\begin{align*}
\mcB_{n,m} \ \coloneqq \ \left\{B\in\{\pm1\}^{n\times m}:B\textbf{1}_m=0\text{ and }B^{\mathsf T}\textbf{1}_n=0\right\}.
\end{align*}
The subsequent lemma shows for fixed $J,K$ (using notation and a similar idea to that of \cite{greenhill2009randomdensebipartitegraphs}), as $n,m\to\infty$, that all $J\times K$ matrices occur with equal probability (up to a $1+o(1)$ factor) as any fixed submatrix of $B$ when $B$ is sampled uniformly from $\mcB_{n,m}$ (or, equivalently, comes from a uniformly random Eulerian orientation). 

We first state a useful inequality. 

\begin{lemma}[Shearer's inequality]
Let $X=(X_1,\ldots,X_n)$ be a collection of random variables, and let $\mcS$ be a family of subsets of $[n]$ such that every $i\in[n]$ is in at least $k$ sets in $\mathcal S$. Then
\begin{align*}
\mathsf H(X_1,\ldots,X_n) \ \leq \  \frac{1}{k}\sum_{S\in\mcS} \mathsf H(X_S),
\end{align*}
where $X_S=(X_i)_{i\in S}$ and $\mathsf H$ denotes Shannon entropy. We take the convention that all entropy is in natural logs (see \cite[Definition 1.1]{Polyanskiy_Wu_2025}).
\end{lemma}

\begin{lemma}\label{lem: uniform choice}
Suppose $B$ be chosen uniformly randomly from $\mcB_{n,m}$ and fix positive integers $J,K$.  
Then for every $A\in\{\pm 1\}^{J\times K}$, as $n,m\to\infty$ we have $\pp(B_{[J],[K]}=A) =  2^{-JK}+o(1).$
\end{lemma} 
\begin{proof} 
Let $\delta = (\delta_1,\ldots,\delta_m)$ be some integers that sum to $0$. Consider the set of $\pm1$-valued matrices $\mcB_\delta$ where the rows all sum to $0$ and for each $i$, the $i$th column sums to $\delta_i$. 
We claim if $\delta_i > \delta_j + 2$, then $\delta' = (\delta'_1,\ldots,\delta'_m)$ with $\delta'_i = \delta_i-2, \delta'_j = \delta_j+2$, and for all other $k$, $\delta'_k  = \delta_k$ will give $|\mcB_{\delta'}| > |\mcB_\delta|$ unless they are both zero. To see this, suppose $\delta_i > \delta_j + 2$. 

It suffices to show if we fix some $\pm1$ values for the remaining $m-2$ columns, if there is a way to fill the $i$th and $j$th columns to get an element of $\mcB_{\delta}$ or an element of $\mcB_{\delta'}$ then there will be strictly more ways to do so for the latter. 
Given that all rows must sum to zero, once the other $m-2$ columns are fixed, if it is possible to fill in the final two columns, then in each row the last two columns must sum to $0$ or $\pm2$. The rows that need $\pm2$ require the final two entries to be $\pm1$ and otherwise we need exactly one of each $\pm1$. These are the only remaining restrictions so the number of ways to complete the last two columns is a binomial coefficient based on which rows have $+1$ in column $i$ and $-1$ in column $j$. Since ${n\choose k + 1} > {n\choose k}$ when $2k \leq n-2$ (or, equivalently, if $n-k \geq k+2$), there will be strictly more ways to fill the last two columns in $\delta'$ as compared to $\delta$.

Thus, the unique maximum of $|\mcB_\delta|$ will occur when $\delta_i = 0$ for all $i$. Since there are at most $(n+1)^m$ choices of $\delta$ with $\mcB_\delta \neq \emptyset$ we conclude $|\mcB_{n,m}| \geq  \binom{m}{m/2}^{n}(n+1)^{-m}$.
Using $\log\binom{m}{m/2}\geq m\log 2-\log(m+1)$, we deduce
\begin{align*} 
\log|\mcB_{n,m}| \ \geq \  n\log\binom{m}{m/2}-m\log(n+1)\ \geq \ nm\log 2-n\log(m+1)-m\log(n+1). 
\end{align*} 
Because $B$ is uniform on $\mcB_{n,m}$, $\mathsf H(B)=\log|\mcB_{n,m}|$. We now apply Shearer's inequality (\cite[Theorem 1.8]{Polyanskiy_Wu_2025}) to the family of all $J\times K$ submatrices $B_{I,L}$, where $I\subseteq[n]$, $|I|=J$, and $L\subseteq[m]$, $|L|=K$. 
Each entry of $B$ occurs in exactly $\binom{n-1}{J-1}\binom{m-1}{K-1}$ members of this family. Therefore, 
\begin{align*} 
\mathsf H(B) \ \leq \  \frac{1}{\binom{n-1}{J-1}\binom{m-1}{K-1}} \sum_{\substack{I\subseteq[n],\,|I|=J\\L\subseteq[m],\,|L|=K}} \mathsf H(B_{I,L}) \ = \  \frac{\binom{n}{J}\binom{m}{K}} {\binom{n-1}{J-1}\binom{m-1}{K-1}} \mathsf H(B_{[J],[K]})\ = \ \frac{nm}{JK}\mathsf H(B_{[J],[K]}), 
\end{align*} 
where the middle equality is because the rows and columns are symmetric. Thus, 
\begin{align*} 
JK\log 2 \ \geq \ \mathsf H(B_{[J],[K]}) \ \geq \  \frac{JK}{mn}\mathsf H(B)\ \geq\ JK\log 2 - JK\left( \frac{\log(n+1)}{n} + \frac{\log(m+1)}{m} \right). 
\end{align*} 
Let $P$ be the distribution $B_{[J], [K]}$ and let $Q$ be the uniform random distribution on $\{\pm1\}^{J\times K}$. Let $D(P\|Q)$ denote the relative entropy. We have 
\begin{align*} 
D(P\|Q) \ = \  \sum_{B'\in\{\pm1\}^{J\times K}} P(B')\log\frac{P(B')}{Q(B')}\ = \ -\mathsf H(P)+JK\log 2 \ = \ o(1). 
\end{align*} 
Pinsker's inequality (\cite[Theorem 7.10]{Polyanskiy_Wu_2025}) implies the total variation between $P$ and $Q$ is $o(1)$. Since the difference between the probabilities assigned to any event is at most the total variation, the claim follows.
\end{proof} 

We can now prove that the $\tfrac e2$ upper bound is optimal by showing a random orientation achieves this up to $o(1)$.

\begin{proof}[Proof of Theorem \ref{prop: random bipartite}.]
Fix some $k$ and put $J = K =k$. Sample $B$ uniformly from $\mcB_{n,m}$.
Lemma \ref{lem: uniform choice} implies every fixed $k\times k$ matrix has probability $2^{-k^2}(1+o(1))$ of occurring as any fixed minor of $B$.
We claim a $k\times k$ matrix $M$ filled with independent $\pm1$-valued mean-$0$ entries has $\ee(\det(M)^2)=k!.$ To see this, consider
\begin{align*}
\ee(\det(M)\det(M)) \ = \ \ee \left(\sum_{\sigma \in S_k} \prod_{i=1}^k M_{i\sigma(i)}\sum_{\tau \in S_k} \prod_{i=1}^k M_{i\tau(i)} \right)
\ = \ \sum_{\sigma \in S_k}\sum_{\tau \in S_k} \prod_{i=1}^k \ee (M_{i\sigma(i)}M_{i\tau(i)}),
\end{align*}
where $\ee$ commutes with the product because of independence. To finish, note that $\ee(M_{i\sigma(i)}M_{i\tau(i)})
\in \{0,1\}$ and is $1$ precisely when $\sigma(i) = \tau(i)$.
Therefore the product over $i$ is $1$ if $\sigma = \tau$ and $0$ otherwise. 

Thus, $\ee\det(B_{S,T})^2 = k!(1+o(1))$ for any $|S| = |T| = k$. By linearity of expectation, we have
\begin{align*}
\ee \sum_{\substack{S\subseteq[n],\,T\subseteq[m]\\|S|=|T|=k}}\det(B_{S,T})^2 \ = \ \binom nk\binom mk\ee\det(B_{[k],[k]})^2 \ = \ 
\left(1+o(1)\right)\frac{(nm)^k}{k!}.
\end{align*}
Multiplying each row by $\frac12$, using \eqref{arb g formula bipartite}, and summing over $k$, we conclude 
\begin{align}
\ee[\arb(G)] \ = \ \left(\frac e2 - o(1)\right) \left(\frac m2\right)^{n-1}\left(\frac n2\right)^{m-1}
\end{align}
and the upper bound (from Theorem \ref{prop:upper bound bipartite}) limiting to the expectation implies the result. 
\end{proof}
The above results imply that the first moment of $f(G) = \arb(G) \left(\frac{2}{m}\right)^{n-1}\left(\frac{2}{n}\right)^{m-1}$ is $\tfrac e2 + o(1)$ and the variance is $o(1)$. This motivates the following question.

\begin{question}
What can one say about the variance of $f(G)$ as functions of $n,m$? In particular, is the variance $\Theta(\min(m,n)^{-1})$?
\end{question}

We now classify, for some choices of $m$ and $n$, what orientations maximize the number of arborescences. Let $J_m$ denote the $m\times m$ matrix filled entirely with $1$. Fix some $m,n$, and put 
\begin{align}
M_0 \ = \ \frac{nm}{4(m-1)}I_m + \frac{n(m-2)}{4(m-1)}J_m.
\end{align}
The eigenvalues of $M_0$ are $\frac{nm}{4}$ with multiplicity $1$ and $\frac{nm}{4(m-1)}$ with multiplicity $m-1$.

\begin{lem}
Suppose $\lambda_1 = \frac{mn}{4} \geq \lambda_2 \geq \cdots \geq \lambda_m \geq 0$ are non-negative real numbers that sum to $\frac{mn}2.$ Let $2\leq k \leq m$. The unique way to maximize $e_k(\lambda_1,\ldots,\lambda_m)$ (recall its definition in \eqref{elem sym poly}) is for $\lambda_2 = \lambda_3 = \cdots = \lambda_m = \frac{nm}{4(m-1)}$.
\end{lem}
\begin{proof}
This follows from the arithmetic--geometric mean inequality (or Maclaurin's inequality). 
\end{proof}

\begin{cor}
Suppose $B$ is a matrix that comes from an Eulerian orientation $G$ of $H$ and satisfies $B^{\mathsf T}B = M_0$. Then $\arb(G) = \maxarb(H)$. If such a $B$ exists and some $B'$ (which comes from some Eulerian orientation $G'$) has $(B')^{\mathsf T}(B') \neq M_0$ then $\arb(G') < \maxarb(H)$.
\end{cor}
\begin{proof}
Said choice of $B$ maximizes all elementary symmetric polynomials. Therefore any other matrix has strictly smaller $e_k(\lambda_1,\ldots,\lambda_m)$ for some $k$ and, accordingly, fewer arborescences. 
\end{proof}

If such a $B$ exists, then we can compute $\maxarb(H)$ explicitly. We get 
\begin{align}
\maxarb(H) \ = \ \left(\frac n2\right)^{m-1}\left(\frac m2 \right)^{n-1} \left(1 + \frac12\sum_{k=2}^m \frac{mk+m-2k}{k} {m-1\choose k-1} (m-1)^{-k}\right).\nonumber
\end{align}

To determine when such a $B$ exists, we use designs.
Recall that a $t-(v,k,\lambda)$ \emph{design} is a pair $(X,\mcX)$ such that $|X| = v$ and $\mcX$ is a multiset containing $k$-element subsets of $X$ (called ``blocks'') such that every $t$-element subset of $X$ is contained in exactly $\lambda$ many elements of $\mcX$. See \cite{colbourn2006handbook} for a more detailed discussion on designs. 

\begin{prop}\label{balanced design}
Matrices $B$ coming from an Eulerian orientation of $H$ and satisfying $B^{\mathsf T} B= M_0$ up to permutations of the rows are in bijective correspondence with $2-(m,\frac{m}{2},\frac{n}{2(m-1)}\frac{m-2}{2})$ designs. We will call such designs \emph{maximizing}.
\end{prop}
\begin{proof}
Suppose there is some $B$ with $B^{\mathsf T}B = M_0$. For the $i$th row, add a block containing precisely the columns $j$ where $B_{ij} = 1$. The condition that $B^{\mathsf T}B = M_0$ implies this is a maximizing design. A simple double counting argument implies that each element occurs in exactly $\frac{n}{2}$ of the blocks.
The inverse map exists by undoing each step.
\end{proof}

We now provide some cases for which there exist maximizing designs. Observe that if a maximizing design exists for some $(m,n)$ then it exists for $(m,an)$ for each $a = 1,2,3,\ldots$ as you can repeat each subset $a$ times.

\begin{prop}
Suppose ${m\choose m/2} \mid n$. Then there is a maximizing design.
\end{prop}
\begin{proof}
For $n = {m\choose m/2}$ take all $(m/2)$-sized subsets of $[m]$ once.  
\end{proof}

Recall that a $m\times m$ matrix $H$ is \emph{Hadamard} if $HH^{\mathsf T} = mI_m$ and $H$ has $\pm 1$-valued entries. Hadamard matrices can only exist if $m=1,2$ or $m$ is a multiple of $4$. If a $m\times m$ Hadamard matrix exists, a weaker divisibility condition is sufficient for there to exist a maximizing design.

\begin{prop}\label{hadamard implies balanced}
Suppose there exists a Hadamard matrix $H$ of order $2m$ and $m-1 \mid n$. Then there is a maximizing design. 
\end{prop}
\begin{proof}
Recalling that $n$ is even, if we prove the result for $n=2(m-1)$ we can repeat it $\frac{n}{2(m-1)}$ times to prove the general case. By multiplying rows and columns by $-1$ appropriately we can, without loss of generality, assume entries in the first row and column of $H$ are all $+1$. Then, every row and column other than the first contains exactly $m$-many of each $\pm 1$. By permuting the columns, we may additionally assume the second row has all the $+1$ in the first $m$ columns and then $-1$ in the last $m$ columns. 

Consider $A = H_{\{3,4,\ldots,2m\}, \{m+1,m+2,\ldots, 2m\}}.$ If we replace the $-1$s with $0$s and follow the procedure in the proof of Proposition \ref{balanced design}, we get an object that we will show is a maximizing design.  

Orthogonality of each row with the first two rows implies each row of $A$ contains $\frac m2$ many of each $\pm 1$. 
Let $m+1 \leq i < j \leq 2m.$ Observe $H_{ai} = H_{aj}$ for exactly $m$ many $a$ (because $(H^{\mathsf T}H)_{ij} = 0$). Two such $a$ are $a=1,2,$ so the orthogonality between the $1$st, $i$th, and $j$th column implies $i$ and $j$ will together occur in exactly $\frac{m}{2}-1$ blocks.
\end{proof}

\begin{conjecture}
If $m-1 \mid n$, then there is a maximizing design. 
\end{conjecture}

Proposition \ref{hadamard implies balanced} says this conjecture is implied by the famous Hadamard conjecture, which states that a $\ell \times \ell$ Hadamard matrix exists when $\ell=1,2$ or when $4\mid \ell$. Recent progress has confirmed this conjecture up to $\ell=2392$. See \cite{egan26} for a recent survey.

\section{An exponential ratio between $\minarb$ and $\maxarb$}

Let $\Gamma = \zz/N\zz$ and $S = \{\pm 1, \pm2,\ldots,\pm k\}$ for some $N>2k$. For this section, let $H = \Cay(\Gamma, S)$ be the Cayley graph. It is defined to have a vertex for each $g \in \Gamma$ and a directed edge between $g$ and $gs$ for each $s\in S$. Since $S$ is closed under taking inverses, we think of $H$ as the undirected graph that merges the directed edges. 

We first compute the number of arborescences for various structured choices of an Eulerian orientation.

\begin{lem}\label{lem: orientation fourire}
Let $S_0$ be a subset of $S$ that contains exactly one of $\pm i$ for each $i \in [k]$. Suppose $G$ is the Eulerian orientation where all edges are directed $t\to t+s$ for each $s \in S_0$ and $t \in \zz/N\zz.$ Then, 
\begin{align*}
\arb(G) \ = \ \frac{1}{N}\prod_{j=1}^{N-1}\left(k - \sum_{s\in S_0}\zeta^{sj} \right),
\end{align*}
where $\zeta = e^{2\pi i/N}$ is a primitive $N$th root of unity.
\end{lem}
\begin{proof}
We look to apply Theorem \ref{matrix tree}. 
It suffices to show the eigenvectors are of the form $e_j = (\zeta^{j}, \zeta^{2j},\zeta^{3j},\ldots,\zeta^{Nj})^{\mathsf T}$ with eigenvalue $k - \sum_{s\in S_0}\zeta^{sj}$. Observe that rotating the coordinates of $e_j$ forward by $s$ is the same as multiplying it by $\zeta^{sj}$, and the $-1$s in the Laplacian corresponding to the edges $t\to t+s$ do exactly this. Summing over each $s$ and noting that the diagonal entries are $k$ finishes the proof.
\end{proof}

We will also need to use the following theorem to control the roots of resulting polynomials.

\begin{thm}[Enestr\"om--Kakeya]\label{enestrom}
Let $p(z) = \sum_{n=0}^d a_n z^n$ be a polynomial of degree $d > 0$ satisfying $0 \leq a_0 \leq a_1 \leq \cdots\leq a_d$. If $p(z) = 0$ for some $z\in\cc$, then $|z| \leq 1$.
\end{thm}

We can use the above results to compute the number of arborescences of various Eulerian orientations. The simplest is $S_0 = \{1,2,\ldots,k\}$. This choice produces products that are relatively easy to control, and yields the following proposition.

\begin{prop}\label{prop: computing arbs fourier}
Fix $k$ and let $S_0 = \{1,2,\ldots,k\}.$ Then for $G$ constructed as in Lemma \ref{lem: orientation fourire}, $\arb(G) = 2k^{N-1}(k+1)^{-1}(1+o(1))$ as $N\to \infty$.
\end{prop}
\begin{proof}
For $k=1$, we have $\arb(G) =1$, so assume $k>1$.
From Lemma \ref{lem: orientation fourire}, we have
\begin{align*}
\arb(G) \ = \  \frac1N \prod_{j=1}^{N-1} (k- \sum_{a\in S_0} \zeta^{aj}) \ = \ \frac1N \prod_{j=1}^{N-1} \left(k- \sum_{a=1}^k \zeta^{aj}\right),
\end{align*}
where $\zeta = e^{2\pi i/N}$ is a primitive $N$th root of unity. We have the following factorization:
\begin{align*}
k- \sum_{a=1}^k \zeta^{aj} \ = \  (1-\zeta^j) R_k(\zeta^j),
\end{align*}
where $R_k(z) = k + (k-1)z + (k-2)z^2 + \cdots + z^{k-1}$. Let $\rho_1,\ldots,\rho_{k-1}$ be the roots of $R_k$. For $x\neq 1$, we have $\prod_{j=1}^{N-1} (1-x\zeta^j) = \frac{1-x^N}{1-x}$, and for $x=1$, the product evaluates to $N$, so 
\begin{align}
\arb(G) \ &= \ \prod_{j=1}^{N-1} R_k(\zeta^j) \ = \ \prod_{j=1}^{N-1} k \prod_{i=1}^{k-1} \left(1-\zeta^j\rho_i^{-1}\right)\ = \ k^{N-1} \prod_{i=1}^{k-1}  \prod_{j=1}^{N-1} \left(1-\zeta^j\rho_i^{-1}\right). \nonumber \\ 
\intertext{Thus,}
\arb(G) \ &= \ k^{N-1} \prod_{i=1}^{k-1} \frac{1-\rho_i^{-N}}{1-\rho_i^{-1}} \ = \ k^{N-1} \left(\frac{R_k(1)}{k}\right)^{-1} \prod_{i=1}^{k-1} \left(1-\rho_i^{-N}\right) \ = \ \frac{2k^{N-1}}{k+1} \prod_{i=1}^{k-1} \left(1-\rho_i^{-N}\right). \nonumber
\intertext{From Theorem \ref{enestrom} applied to $R_k\left(\frac{k}{z(k-1)}\right)z^{k-1}$, we know that for each $i$ we have 
$\frac{k}{k-1} \leq |\rho_i|$. Thus, }
\arb(G) \ &= \  \frac{2k^{N-1}}{k+1} (1 + o(1)). \hfill \qedhere \nonumber
\end{align}
\end{proof}

Note that the same proof suffices so long as $\frac{N}{k\log k} \to \infty$ as then $\rho_i^{-N} = o(1/k)$.
Next, to prove an exponential gap, we provide an explicit construction for $k=3$. 

\begin{lem}\label{lem: specific small}
Let $N>6$. The Eulerian orientation $G$ of $\Cay(\zz/N\zz, \{\pm 1, \pm 2, \pm 3\})$ coming from $S_0 = \{1,2,-3\}$ (as in Lemma \ref{lem: orientation fourire}) has $\arb(G) = \frac{N}{7} \mu^N(1+o(1))$, where $\mu \approx 2.32471$ is the unique real root of $z^3-3z^2+2z-1 = 0$.
\end{lem}
\begin{proof}
By Lemma \ref{lem: orientation fourire}, the number of arborescences is 
\begin{align*}
\arb(G) \ = \  \frac{1}{N} \prod_{j=1}^{N-1} (3- \zeta^j - \zeta^{2j} - \zeta^{-3j}).
\end{align*}
Put $P(z) = 3-z-z^2 - z^{-3}$. Then $P(z) = -z^{-3}(z-1)^2Q(z)$ for $Q(z) = z^3+3z^2+2z+1$. One can confirm that $Q$ has a unique real root $-\mu$ (for $\mu$ as in the lemma statement) and the other two roots are complex numbers $\alpha$ and $\bar\alpha$. Then by an analogous argument to Proposition \ref{prop: computing arbs fourier}, we get 
\begin{align*}
\arb(G) \ &= \ \frac{N}{Q(1)}(\mu^N - (-1)^N)(1-\alpha^N)(1-\bar\alpha^N).
\end{align*}
Note that $Q(1)=7$ and $\alpha\bar\alpha\mu = 1,$ so $|\alpha|<1$, and thus the result follows.
\end{proof}

These two results together immediately imply Theorem \ref{prop: exponential gap}. The base of the exponential is an algebraic integer (it is the unique real root of $z^3-6z^2+27z-27$) but it is not clear if it is the maximum possible base. This motivates the following question.

\begin{question}
Does this maximize $\frac{\maxarb(H)}{\minarb(H)}$ as a function of the number of vertices?
\end{question}

\section*{Acknowledgements}
This research was conducted at the University of Minnesota Duluth REU, which was funded by Jane Street Capital, Axiom Math AI, and a donation from Larry Penn. The author would like to thank Joe Gallian and Colin Defant for running an amazing REU and finding interesting problems. The author would also like to thank Mark Saengrungkongka and Carl Schildkraut for advice and comments on this exposition and the research it is based on. 
This research used AI models in minor ways to accelerate literature searching as well as spot typographical and other minor errors in the exposition.

\printbibliography

@article{bandekar2024extremalnumberarborescences,
	title={Extremal Number of Arborescences}, volume={32}, url={https://www.combinatorics.org/ojs/index.php/eljc/article/view/v32i4p65}, 
	author={Bandekar, Aditya and Csikv{\'a}ri, P{\'e}ter and Mascuch, Benjamin and T{\'a}rk{\'a}nyi, Damj{\'a}n and Telekes, M{\'a}rton and T{\'o}thm{\'e}r{\'e}sz, Lilla}, 
	title   = {Extremal Number of Arborescences},
    journal = {The Electronic Journal of Combinatorics},
    volume  = {32},
    number  = {4},
    year    = {2025},
    pages   = {P4.65},
    doi     = {10.37236/135171}
}

@book{Polyanskiy_Wu_2025, 
	place={Cambridge}, 
	title={Information Theory: From Coding to Learning}, 
	publisher={Cambridge University Press}, 
	author={Polyanskiy, Yury and Wu, Yihong}, 
	year={2025}
}

@article{egan26,
  title={Recent progress in the construction of Hadamard matrices},
  author={Egan, Ronan and Kotsireas, Ilias S. and London, Stephen and {\'O} Cath{\'a}in, P{\'a}draig},
  journal={arXiv:2610.27175},
  year={2026}
}

@book{colbourn2006handbook,
  title     = {Handbook of Combinatorial Designs},
  editor    = {Colbourn, Charles J. and Dinitz, Jeffrey H.},
  edition   = {2},
  year      = {2006},
  publisher = {Chapman and Hall/CRC},
  address   = {Boca Raton, FL},
  isbn      = {9781584885061}
}

@book{vershynin2018high,
  author    = {Roman Vershynin},
  title     = {High-Dimensional Probability:
               An Introduction with Applications in Data Science},
  series    = {Cambridge Series in Statistical and Probabilistic Mathematics},
  volume    = {47},
  publisher = {Cambridge University Press},
  year      = {2018},
  doi       = {10.1017/9781108231596}
}

@book{Simon2005TraceIdeals,
  author    = {Barry Simon},
  title     = {Trace Ideals and Their Applications},
  edition   = {2},
  series    = {Mathematical Surveys and Monographs},
  volume    = {120},
  publisher = {American Mathematical Society},
  address   = {Providence, RI},
  year      = {2005}
}

@book{godsil2001algebraic,
  author    = {Godsil, Chris and Royle, Gordon},
  title     = {Algebraic Graph Theory},
  series    = {Graduate Texts in Mathematics},
  volume    = {207},
  publisher = {Springer},
  address   = {New York},
  year      = {2001},
  doi       = {10.1007/978-1-4613-0163-9}
}

@book{lawler2010random,
  author    = {Lawler, Gregory F. and Limic, Vlada},
  title     = {Random Walk: A Modern Introduction},
  series    = {Cambridge Studies in Advanced Mathematics},
  volume    = {123},
  publisher = {Cambridge University Press},
  address   = {Cambridge},
  year      = {2010},
  doi       = {10.1017/CBO9780511750854}
}

@article{mckay1990asymptotic,
  author  = {McKay, Brendan D.},
  title   = {The Asymptotic Numbers of Regular Tournaments, Eulerian Digraphs and Eulerian Oriented Graphs},
  journal = {Combinatorica},
  volume  = {10},
  pages   = {367--377},
  year    = {1990},
  doi     = {10.1007/BF02128671}
}

@article{McKayWang1996,
  author  = {McKay, Brendan D. and Wang, Xiaoji},
  title   = {Asymptotic Enumeration of Tournaments with a Given Score Sequence},
  journal = {Journal of Combinatorial Theory, Series A},
  volume  = {73},
  number  = {1},
  pages   = {77--90},
  year    = {1996},
  doi     = {10.1006/jcta.1996.0003}
}

@article{higashitani2019arithmetic,
  author  = {Higashitani, Akihiro and Jochemko, Katharina and Micha{\l}ek, Mateusz},
  title   = {Arithmetic aspects of symmetric edge polytopes},
  journal = {Mathematika},
  volume  = {65},
  number  = {3},
  pages   = {763--784},
  year    = {2019},
  doi     = {10.1112/S0025579319000147},
  url     = {https://doi.org/10.1112/S0025579319000147}
}

@article{dali2022many,
  author  = {D'Al{\`i}, Alessio and Delucchi, Emanuele and Micha{\l}ek, Mateusz},
  title   = {Many faces of symmetric edge polytopes},
  journal = {The Electronic Journal of Combinatorics},
  volume  = {29},
  number  = {3},
  pages   = {Paper No. 3.24},
  year    = {2022},
  doi     = {10.37236/10387},
  url     = {https://doi.org/10.37236/10387}
}

@article{chen2023facets,
  author  = {Chen, Tianran and Davis, Robert and Korchevskaia, Evgeniia},
  title   = {Facets and facet subgraphs of symmetric edge polytopes},
  journal = {Discrete Applied Mathematics},
  volume  = {328},
  pages   = {139--153},
  year    = {2023},
  doi     = {10.1016/j.dam.2022.11.015},
  url     = {https://doi.org/10.1016/j.dam.2022.11.015}
}

@article{kalman2023hstar,
  author  = {K{\'a}lm{\'a}n, Tam{\'a}s and T{\'o}thm{\'e}r{\'e}sz, Lilla},
  title   = {{$h^*$}-vectors of graph polytopes using activities of dissecting spanning trees},
  journal = {Algebraic Combinatorics},
  volume  = {6},
  number  = {6},
  pages   = {1637--1651},
  year    = {2023},
  doi     = {10.5802/alco.318},
  url     = {https://doi.org/10.5802/alco.318}
}

@article{bestthm,
	title = "Circuits and trees in oriented linear graphs",
	author = {{van Aardenne-Ehrenfest}, Tatjana and {de Bruijn}, {Nicolaas Govert}},
	year = "1951",
	volume = "28",
	pages = "203--217",
	journal = "Simon Stevin: Wis- en Natuurkundig Tijdschrift",
	issn = "0037-5454",
}

@misc{greenhill2009randomdensebipartitegraphs,
      title={Random dense bipartite graphs and directed graphs with specified degrees}, 
      author={Catherine Greenhill and Brendan D. McKay},
      year={2009},
      eprint={math/0701600},
      archivePrefix={arXiv},
      primaryClass={math.CO},
      url={https://arxiv.org/abs/math/0701600}, 
}

\end{document}